\documentclass[11pt,reqno]{amsart}
\usepackage[T1]{fontenc}
\usepackage{lmodern,microtype}
\usepackage{amsmath,amssymb,amsthm,mathtools,mathrsfs}
\usepackage[hmargin=1.12in,vmargin=0.87in]{geometry}
\usepackage[hidelinks]{hyperref}
\usepackage{enumitem}
\usepackage{xcolor}
\usepackage{tikz}
\usepackage{float}
\usepackage{needspace}
\setlist[enumerate]{itemsep=2pt,topsep=4pt}
\hypersetup{pdftitle={The Sharp Gaussian-Type Threshold for Banach-Valued Fourier Restriction},pdfauthor={Rishad Shahmurov; Veli Shahmurov},pdfsubject={Stein--Tomas restriction, Gaussian type, and Schatten--Lorentz ideals}}
\numberwithin{equation}{section}
\newtheorem{theorem}{Theorem}[section]
\newtheorem{proposition}[theorem]{Proposition}
\newtheorem{corollary}[theorem]{Corollary}
\newtheorem{lemma}[theorem]{Lemma}
\theoremstyle{definition}
\newtheorem*{typedefinition}{Definition (Gaussian type)}
\newtheorem*{gammaremark}{Remark (Gaussian radonification and square functions)}
\newtheorem*{typeremark}{Remark (Type, cotype and Banach-space geometry)}
\theoremstyle{remark}
\newtheorem{remark}[theorem]{Remark}
\newcommand{\R}{\mathbb R}
\newcommand{\C}{\mathbb C}

\newcommand{\E}{\mathbb E}

\newcommand{\ga}{\gamma}
\newcommand{\Sh}{\mathfrak{S}}
\newcommand{\one}{\mathbf 1}
\newcommand{\op}{\mathrm{op}}
\newcommand{\rank}{\operatorname{rank}}
\newcommand{\tr}{\operatorname{Tr}}
\newcommand{\norm}[1]{\left\lVert#1\right\rVert}

\newcommand{\pair}[2]{\left\langle #1,#2\right\rangle}
\newcommand{\dd}{\,d}
\title[Sharp Gaussian-type threshold for Fourier restriction]{The Sharp Gaussian-Type Threshold for Banach-Valued Fourier Restriction}
\author{Rishad Shahmurov}
\address{Cellular Products Research and Development, Roswell, Georgia, USA}
\email{rshahmurov@crimson.ua.edu}
\author{Veli Shahmurov}
\address{Department of Industrial Engineering, Antalya Bilim University, 07190 Antalya, Turkey; Azerbaijan State Economic University, AZ1001 Baku, Azerbaijan}
\email{veli.sahmurov@antalya.edu.tr}
\date{2 December 2026}
\begin{document}
\begin{abstract}
We determine the sharp Gaussian-type hypothesis for the Banach-valued Stein--Tomas theorem on smooth compact hypersurfaces of nonvanishing Gaussian curvature in every dimension $d\ge2$. At the critical exponent $p_d=2(d+1)/(d+3)$, boundedness forces attained Gaussian type $p_d$, whereas $q_d=2(d+1)/(d+2)$ is the smallest attained type guaranteeing boundedness for every Banach space of that type. The restriction norm is bounded linearly by the type constant, and this dependence is optimal. The proof combines separation of orthonormal extension densities of different ranks with a physical-space allocation and a single Gaussian dual functional. As a scalar consequence we obtain the sharp refinement $\norm{M_v E_S}_{\Sh^{2(d+1),d+1}}\lesssim_S\norm v_{d+1}$. For attained type $q$, the full sharp universal range is $1\le p\le\min\{p_d,dq/(d-1+q)\}$, including equality. We also obtain the corresponding sharp trace-ideal refinement. Applications include occupation-number estimates and free spectral-band response.
\end{abstract}
\maketitle

\section{Introduction and main results}

The classical Stein--Tomas theorem is an estimate for the Fourier transform restricted to a curved hypersurface. Let $d\ge2$ and let $S\subset\R^d$ be a nonempty smooth compact embedded hypersurface with nonvanishing Gaussian curvature (with smooth charts up to the boundary if there is a boundary). Equip it with a smooth strictly positive surface density $d\sigma$, normalized by $\sigma(S)=1$, and set $H=L^2(S,d\sigma)$. Stein--Tomas \cite{Tomas,Stein} asserts
\[
 \|\widehat f|_S\|_{L^2(S)}\le C_S\|f\|_{L^{p_d}(\R^d)}.
\]
The scalar endpoint exponent $p_d$ is sharp. We determine the sharp type hypothesis for its Banach-valued analogue. The two exponents governing the problem are
\begin{equation}\label{eq:critical-exponents}
 p_d=\frac{2(d+1)}{d+3},\qquad q_d=\frac{2(d+1)}{d+2}.
\end{equation}
For a complex Banach space $X$, write
\begin{equation}\label{eq:frt}
 C_p(X;S)=\norm{R_S}_{L^p(\R^d;X)\to\ga(H,X)},\qquad
 R_S f=\widehat f|_S,
\end{equation}
where $C_p=\infty$ if boundedness fails. Boundedness at $p_d$ forces attained type $p_d$; our main result is that attained type $q_d$ suffices universally and is sharp in this sense. We use the Fourier convention $\widehat f(\omega)=\int e^{-ix\cdot\omega} f(x)\dd x$.

The target $\ga(H,X)$ consists of Gaussian radonifying operators, whose norm measures the mean-square size of a Gaussian randomization. For Hilbert targets this is the Hilbert--Schmidt norm, recovering the usual $L^2(S;X)$ estimate. For finite-cotype function lattices it is equivalent to a square-function norm. Precise definitions and the role of the curved Fourier covariance are explained in Sections~\ref{sec:gamma-prelim} and \ref{sec:probabilistic-prelim}.

\Needspace{10\baselineskip}
\begin{typedefinition}
Let $X$ be a Banach space and $1\le q\le2$. We say that $X$ has \emph{Gaussian type $q$} if there exists a finite constant $T$ such that, for every $N\ge1$ and every $x_1,\ldots,x_N\in X$,
\begin{equation}\label{eq:type}
 \left(\E\norm{\sum_{i=1}^N g_i x_i}_X^2\right)^{1/2}
 \le T\left(\sum_{i=1}^N\norm{x_i}_X^q\right)^{1/q},
\end{equation}
where $\E$ denotes expectation and $(g_i)$ are independent standard Gaussians (normalized by $\E|g_i|^2=1$, circular complex for complex $X$). The optimal constant is $T_q(X)$ (infinite if no finite constant exists). The optimal type index is $q_X=\sup\{q\in[1,2]:T_q(X)<\infty\}$. It is \emph{attained} when $T_{q_X}(X)<\infty$. Having attained type $q$ means $T_q(X)<\infty$, whether or not $q=q_X$.
\end{typedefinition}

Type is monotone: $T_u(X)\le T_q(X)$ for $1\le u\le q\le2$. Hilbert spaces have type $2$, and standard $L^t$ and Schatten spaces $\Sh^t$ ($1\le t<\infty$) have optimal attained type $\min(t,2)$. Section~\ref{sec:type-prelim} collects the main geometric properties.

\subsection*{The complete type landscape in dimension three}
The necessary type $p_d$ and the sharp universal sufficient type $q_d$ are separated by
\[
 q_d-p_d=\frac{2(d+1)}{(d+2)(d+3)}>0;
 \qquad d=3:\quad p_3=\frac43,\quad q_3=\frac85,\quad q_3-p_3=\frac4{15}.
\]
Figure~\ref{fig:type-landscape} summarizes the full three-dimensional result for spaces whose optimal type $q_X$ is attained. The necessary boundary is $p\le q_X$, the universal boundary is $p\le3q_X/(2+q_X)$, and the scalar barrier is $p\le4/3$.

\begin{figure}[H]
\centering
\small
\begin{tikzpicture}[x=354pt,y=380pt,font=\small]
  \definecolor{phaseGood}{RGB}{224,239,235}
  \definecolor{phaseMixed}{RGB}{250,235,207}
  \definecolor{phaseBad}{RGB}{234,234,234}
  \definecolor{phaseGreen}{RGB}{28,103,89}
  \definecolor{phaseAmber}{RGB}{151,93,28}
  \pgfmathsetmacro{\qNec}{4/3}
  \pgfmathsetmacro{\qSuf}{8/5}
  \pgfmathsetmacro{\pTop}{1/3}
  \fill[phaseMixed] (1,0) -- (\qNec,\pTop) -- (2,\pTop) -- (2,0) -- cycle;
  \fill[phaseBad] (1,0) -- (\qNec,\pTop) -- (1,\pTop) -- cycle;
  \fill[phaseGood] (1,0) -- plot[domain=1:1.6,samples=100]
    (\x,{3*\x/(2+\x)-1}) -- (2,\pTop) -- (2,0) -- cycle;
  \foreach \pp/\lab in {0/{1},0.1/{1.1},0.2/{1.2},0.3/{1.3}} {
    \draw[black!12,line width=.3pt] (1,\pp) -- (2,\pp);
    \draw (1,\pp) -- ++(-.009,0) node[left,inner sep=2pt] {$\lab$};
  }
  \draw[phaseAmber,densely dashed,line width=.8pt] (1,0)--(\qNec,\pTop);
  \draw[phaseGreen,line width=1.25pt] plot[domain=1:1.6,samples=100]
    (\x,{3*\x/(2+\x)-1}) -- (2,\pTop);
  \draw[black!75,line width=.55pt] (1,0)--(2,0)--(2,\pTop);
  \draw[black!75,line width=.55pt] (1,0)--(1,\pTop)--(2,\pTop);
  \draw (1,\pTop)--++(-.009,0) node[left,inner sep=2pt] {$4/3$};
  \foreach \qq/\lab in {1/{1},1.333333/{4/3},1.5/{3/2},1.6/{8/5},2/{2}} {
    \draw (\qq,0)--++(0,-.008) node[below,inner sep=2pt] {$\lab$};
  }
  \fill[phaseAmber] (\qNec,\pTop) circle[radius=2pt];
  \fill[phaseGreen] (\qSuf,\pTop) circle[radius=2pt];
  \node[align=center,font=\footnotesize] at (1.10,.272) {Impossible};
  \node[align=center,text=phaseAmber,font=\footnotesize] at (1.38,.291)
    {Geometry-\\dependent};
  \node[align=center,text=phaseGreen] at (1.70,.115)
    {Universal boundedness\\[-1pt]\footnotesize (including the boundary)};
  \node[rotate=47,text=phaseAmber,font=\scriptsize,inner sep=1pt,anchor=south]
    at (1.19,.19) {$p=q_X$};
  \node[rotate=29,text=phaseGreen,font=\scriptsize,inner sep=1pt,anchor=north]
    at (1.29,{3*1.29/(2+1.29)-1}) {$p=3q_X/(2+q_X)$};
  \node[above,font=\footnotesize] at (1.78,\pTop) {Scalar endpoint $p=4/3$};
  \node[below,font=\small] at (1.5,-.053) {Optimal attained Gaussian type $q_X$};
  \node[rotate=90,font=\small] at (.857,.167) {Restriction exponent $p$};
\end{tikzpicture}

\medskip
\renewcommand{\arraystretch}{1.15}
\begin{tabular}{@{}ll@{}}
\hline
Optimal attained type $q_X$ & Critical spherical restriction \\
\hline
$1\le q_X<4/3$ & Impossible \\
$q_X=4/3$ & Positive and negative examples \\
$4/3<q_X<8/5$ & Positive and negative examples at every type \\
$q_X=8/5$ & Universally positive \\
$8/5<q_X\le2$ & Universally positive \\
\hline
\end{tabular}
\caption{The restriction landscape on $\mathbb S^2$ for nonzero spaces of optimal attained type $q_X$. Universal boundedness holds for $1\le p\le p_{\mathrm{univ}}(q_X)=\min\{4/3,3q_X/(2+q_X)\}$. Both positive and negative spaces occur for $p_{\mathrm{univ}}(q_X)<p\le\min\{q_X,4/3\}$; restriction is impossible for $p>\min\{q_X,4/3\}$. The table records the critical slice $p=4/3$.}
\label{fig:type-landscape}
\end{figure}

\Needspace{6\baselineskip}
In the geometry-dependent region, $\ell^{q_X}$ is positive, while the phase-hull construction (Sections~\ref{sec:sharp} and \ref{sec:general-range}) gives negative examples of the same optimal attained type after adjoining $\ell^{q_X}$. Thus neither endpoint of the critical three-dimensional type landscape is undecided: type $4/3$ is necessary but not sufficient, whereas attained type $8/5$ is universally sufficient. The intrinsic geometry on $[4/3,8/5)$ remains open. Without attainment at $q_X=4/3$, restriction fails; at $q_X=8/5$, the universal guarantee requires attainment.

The following theorem is the main result of the paper, establishing the sharp universal type threshold and optimal dependence on the type constant.

\begin{theorem}\label{thm:main}
Let $d\ge2$ and let $S$ be as above. For $1\le q\le2$, critical restriction holds for every complex Banach space of attained Gaussian type $q$ if and only if $q\ge q_d$. At $q=q_d$ one has
\begin{equation}\label{eq:main}
 \boxed{\quad\norm{R_S f}_{\ga(H,X)}
 \le C_S T_{q_d}(X)\norm f_{L^{p_d}(\R^d;X)}.\quad}
\end{equation}
For every $q<q_d$ there are finite-dimensional spaces with uniformly bounded type-$q$ constants and unbounded critical restriction constants, and a separable space of attained type $q$ on which critical restriction fails. The linear dependence on the type constant is optimal: for $J\ge2$,
\begin{equation}\label{eq:maxmain}
 C_{p_d}(\ell^\infty_J;S)\asymp_S
 T_{q_d}(\ell^\infty_J)\asymp_d
 (1+\log J)^{d/(2(d+1))}.
\end{equation}
\end{theorem}

\Needspace{6\baselineskip}
The following corollary gives Banach-valued analogues of the classical Stein--Tomas endpoints.

\begin{corollary}\label{cor:critical-ST}
For complex Banach spaces, the following critical estimates hold whenever the indicated type constant is finite:
\[
 \norm{\widehat f|_{\mathbb S^1}}_{\ga(L^2(\mathbb S^1),X)}
 \lesssim T_{3/2}(X)\norm f_{L^{6/5}(\R^2;X)},
\]
\begin{equation}\label{eq:three}
 \boxed{\quad\norm{\widehat f|_{\mathbb S^2}}_{\ga(L^2(\mathbb S^2),X)}
 \lesssim T_{8/5}(X)\norm f_{L^{4/3}(\R^3;X)}.\quad}
\end{equation}
The necessary attained types are $6/5$ and $4/3$, respectively; the universally sufficient attained types $3/2$ and $8/5$ are sharp, including equality. At every optimal attained type in $[6/5,3/2)$ in dimension two, or $[4/3,8/5)$ in dimension three, both boundedness and failure occur among individual Banach spaces.
\end{corollary}
\begin{proof}
Substitute $d=2,3$ in Theorem~\ref{thm:main}. Necessity follows from Proposition~\ref{prop:necessary}. For any intermediate type $q$, Corollary~\ref{cor:lebesgue} gives the positive example $\ell^q$; adjoining $\ell^q$ to a negative type-$q$ example from Section~\ref{sec:sharp} preserves failure and makes the optimal attained type exactly $q$.
\end{proof}
The estimates require no UMD, lattice or Fourier-type assumption. The sharpness assertion in \eqref{eq:maxmain} concerns worst-case dependence on the type constant, not an equivalence between type and restriction constants for every space.

\subsection*{A sharp scalar trace-ideal consequence}
Let $E_S$ denote scalar Fourier extension and $M_v$ multiplication by $v$. We use $\Sh^{a,b}$ for the Schatten--Lorentz ideal, with $\Sh^{a,a}=\Sh^a$ (see Section~\ref{sec:operator-prelim} for precise notation). For the critical exponent $p=p_d$ set
\begin{equation}\label{eq:parameters}
 r=\frac{d+1}{d-1}=\frac{p'}2,\qquad s=\frac{d+1}2=r',\qquad
 a=d+1,\qquad \alpha=\frac{d}{d+1}=1-\frac1a.
\end{equation}
In particular, $q_d=2a/(a+1)$ and $1/p=1/2+1/(2s)$. The weighted orthonormal restriction theorem of Frank and Sabin \cite{FS} gives $\norm{M_vE}_{\Sh^{2(d+1)}}\lesssim_S\norm v_{d+1}$. Our argument improves its secondary index.

\begin{theorem}\label{thm:scalar}
For $v\in L^{d+1}(\R^d)$,
\begin{equation}\label{eq:scalar}
 \boxed{\quad\norm{M_v E_S}_{\Sh^{2(d+1),d+1}}\le C_S\norm v_{d+1}.\quad}
\end{equation}
The corresponding estimate in $\Sh^{2(d+1),b}$ holds if and only if $b\ge d+1$. Equivalently, for $w\ge0$ in $L^s(\R^d)$,
\begin{equation}\label{eq:C42}
 \norm{E_S^*M_w E_S}_{\Sh^{a,s}}\lesssim_S\norm w_s,
\end{equation}
with the endpoint parameters \eqref{eq:parameters} and optimal secondary index $s$.
\end{theorem}

\Needspace{4\baselineskip}
In dimension three, we obtain the following sharp trace-ideal estimates.

\begin{corollary}\label{cor:trace3}
In dimension three, for $v\in L^4(\R^3)$ and $w\ge0$ in $L^2(\R^3)$,
\[
 \norm{M_vE_S}_{\Sh^{8,4}}\lesssim_S\norm v_4,
 \qquad
 \norm{E_S^*M_wE_S}_{\Sh^{4,2}}\lesssim_S\norm w_2.
\]
The corresponding secondary indices $4$ and $2$ are optimal. In particular, for any finite orthonormal family $(h_j)$ in $L^2(S)$ and scalar coefficients $(\nu_j)$,
\[
 \left\|\sum_j\nu_j|E_Sh_j|^2\right\|_{L^2(\R^3)}
 \lesssim_S\norm{\nu}_{\ell^{4/3,2}}.
\]
\end{corollary}
\begin{proof}
Set $d=3$ in Theorem~\ref{thm:scalar} and use Schatten--Lorentz trace duality.
\end{proof}
In general dimension, by trace duality, \eqref{eq:C42} has the equivalent orthonormal-density form
\[
 \left\|\sum_i\nu_i|Eh_i|^2\right\|_{r}
 \lesssim_S\norm{\nu}_{\ell^{a',s'}}
\]
for orthonormal $(h_i)$ and finitely supported coefficients (up to equivalent Lorentz norms). Positivity permits reduction to nonnegative coefficients and weights.

\subsection*{The full restriction range and individual geometry}
The endpoint theorem is part of a sharp result for every physical exponent. Theorem~\ref{thm:range} proves that, on the same hypersurfaces, the estimate holds for every Banach space of attained type $q$ exactly in the range
\[
 1\le p\le\min\left\{p_d,\frac{dq}{d-1+q}\right\}.
\]
In particular the boundary is included, not merely its interior. Corollary~\ref{cor:closed-ranges} also realizes every intermediate individual restriction threshold at a fixed optimal attained type $q\in[4/3,8/5]$ in dimension three. The universal theorem does not classify individual spaces: $L^t$ and $\ell^t$ are positive for $t\ge p$ (Corollary~\ref{cor:lebesgue}), as are the ordinary Schatten classes $\Sh^t$, $1<t<\infty$, in the companion work \cite{Schatten}. The phase-hull construction proves failure below the universal threshold, and the Lorentz examples fail at attained type $4/3$ \cite{Lorentz,Creekmore}. Section~\ref{sec:examples} also separates spherical restriction from the critical fractional Gaussian embedding.

\subsection*{Relation to earlier work and proof strategy}
Bak and Seeger \cite{BakSeeger} strengthen the scalar physical-domain norm to $L^{p_d,2}$. The orthonormal restriction and Strichartz estimates of Frank--Lewin--Lieb--Seiringer and Frank--Sabin \cite{FLLS,FS}, localized to curved graph patches using the energy--decay framework of Keel and Tao \cite{KeelTao}, provide the scalar starting point; see also \cite{BHLNS} for related Lorentz-sequence refinements. Our proof separates densities of different angular ranks by complementary mixed norms, allocates the physical budget, and uses one common Gaussian dual functional. This produces the endpoint itself and the optimal linear type dependence; the argument also gives the sharp secondary Schatten index.

On the Banach side, the type--Besov characterization of Kalton--van Neerven--Veraar--Weis \cite{KNVW}, the type/cotype multiplier theory of Rozendaal--Veraar \cite{RV}, and the operator/Banach-space duality of de la Salle \cite{deLaSalle} concern related but distinct estimates. Here the input is the Bochner $L^p$ space and the output is the Gaussian restriction norm. The companion Schatten, Lorentz and angular Besov results \cite{Schatten,Lorentz,Besov} address coefficient geometry or scalar angular-frequency summability; none is used as a premise in the proofs of the universal threshold, its sharpness or the scalar refinement. In particular, the coefficient Lorentz growth $(1+\log D)^{|3/4-1/b|}$ on $\ell_D^{4/3,b}$ ($1\le b<\infty$) is distinct from both physical-domain and singular-value Lorentz refinements.

\medskip\noindent\textit{Organization.} Section~\ref{sec:preliminaries} gives the definitions and geometric background. Sections~\ref{sec:rank}--\ref{sec:sharp} develop the proof and sharpness. Section~\ref{sec:general-range} treats the full range, Section~\ref{sec:examples} individual coefficient geometry, and Section~\ref{sec:classical-applications} classical recovery and applications.

\Needspace{8\baselineskip}
\section{Definitions, notation and geometric preliminaries}\label{sec:preliminaries}

\subsection{Gaussian expectation, radonification and square functions}\label{sec:gamma-prelim}
On an auxiliary probability space $(\Omega_0,\mathcal F,\mathbb P)$, expectation is integration against the probability measure: $\E Z=\int_{\Omega_0}Z\,d\mathbb P$ for an integrable scalar or Bochner-integrable random variable. If $g$ is a standard real Gaussian, then $\E F(g)=(2\pi)^{-1/2}\int_\R F(t)e^{-t^2/2}\dd t$. We use standard circular complex Gaussians $g_j=(\xi_j+i\eta_j)/\sqrt2$, with all $\xi_j,\eta_j$ independent standard real Gaussians. Thus $\E g_j=0$, $\E(g_i\overline{g_j})=\delta_{ij}$ and $\E(g_i g_j)=0$.

For a finite-rank operator $T:H\to X$, set $G_T=\sum_{j=1}^N g_jTh_j$, where $(h_j)_{j=1}^N$ is an orthonormal basis of $(\ker T)^\perp$. Its Gaussian radonifying norm is
\[
 \boxed{\quad\norm{T}_\ga=\left(\E\norm{\sum_jg_jTh_j}_X^2\right)^{1/2}=\left(\E\norm{G_T}_X^2\right)^{1/2}.\quad}
\]
Equivalently, writing $dV$ for Lebesgue measure on $\C^N$,
\[
 \norm{T}_\ga^2=\frac{1}{\pi^N}\int_{\C^N}
 \norm{\sum_{j=1}^N z_jTh_j}_X^2e^{-\sum_{j=1}^N|z_j|^2}\dd V(z).
\]
Although $\E G_T=0$, its mean-square norm need not vanish. The latter measures the size of the Gaussian fluctuations, not the norm of their mean. Completion of finite-rank operators in this norm gives $\ga(H,X)$. For separable $H$ this is equivalently the class of operators for which the Gaussian series along an orthonormal basis converges in $L^2(\Omega_0;X)$ \cite{vanNeerven,HNVW}.

More precisely, a finite-rank test function defines the linear operator
\[
 T_fh=\int_S h(\omega)\widehat f(\omega)\dd\sigma(\omega)
 =\int_{\R^d}\pair{h}{u_x}f(x)\dd x,\qquad u_x(\omega)=e^{ix\cdot\omega},
\]
with the Hilbert inner product linear in its first variable.

\begin{gammaremark}
The following classical properties explain the role of $\ga(H,X)$ as the target space of the restriction operator; see \cite{vanNeerven,HNVW}.
\begin{itemize}[leftmargin=1.25em,label=\textbullet,itemsep=2pt,topsep=2pt,parsep=0pt,partopsep=0pt]
\item \textbf{Invariance, covariance and moments.} Unitary invariance of the standard Gaussian law gives basis independence. The centered circular Gaussian law of $G_T$ is determined by its covariance, whose scalar entries are
\[
 \E\big[x^*(G_T)\overline{y^*(G_T)}\big]
 =\sum_j x^*(Th_j)\overline{y^*(Th_j)},\qquad x^*,y^*\in X^*.
\]
By Gaussian moment equivalence (Kahane--Khintchine), $(\E\norm{G_T}_X^r)^{1/r}\asymp_r\norm{T}_\ga$ for each fixed $0<r<\infty$.
\item \textbf{Ideal property.} For composable bounded maps $A:H_0\to H$ and $B:X\to Y$, with $H_0$ Hilbert, $\norm{BTA}_{\ga(H_0,Y)}\le\norm B\norm T_\ga\norm A$. In particular angular orthogonal projections can be chosen freely in restriction estimates.
\item \textbf{Hilbert-valued reduction.} If $K$ is a Hilbert space, Gaussian orthogonality eliminates all cross terms:
\[
 \norm{T}_{\ga(H,K)}^2=\sum_j\norm{Th_j}_K^2=\norm T_{\Sh^2(H,K)}^2.
\]
Thus $\ga(H,K)=\Sh^2(H,K)$ isometrically, and the scalar or Hilbert-valued restriction target is precisely $L^2(S;K)$.
\item \textbf{Square functions and function lattices.} If $Th_j=x_j$ are functions on a measure space $(M,\mu)$, their square function is the pointwise standard deviation
\[
 \mathcal S(x_j)(s)=\left(\sum_j|x_j(s)|^2\right)^{1/2}
 =\left(\E\left|\sum_j g_jx_j(s)\right|^2\right)^{1/2}.
\]
For $X=L^t(M)$, $1\le t<\infty$, Fubini and the scalar Gaussian moment formula give, with $c_t=(\E|g_1|^t)^{1/t}$,
\[
 \left(\E\norm{G_T}_{L^t}^t\right)^{1/t}=c_t\norm{\mathcal S(x_j)}_{L^t},
 \qquad\norm{T}_\ga\asymp_t\norm{\mathcal S(x_j)}_{L^t}.
\]
The last equivalence also holds in finite-cotype Banach function lattices, with lattice-dependent constants. For a finite tensor $f$ in the restriction problem it gives
\[
 \norm{R_S f}_{\ga(H,X)}\asymp_X
 \left\|\left(\int_S|\widehat f(\omega,\cdot)|^2\dd\sigma(\omega)\right)^{1/2}\right\|_X.
\]
The square function records quadratic accumulation before the outer lattice norm is taken, just as in randomized Littlewood--Paley square functions; in general it is not the Bochner norm $L^2(S;X)$.
\item \textbf{Noncommutative square functions.} For $x_j=A_j\in\Sh^t$ and $2\le t<\infty$, noncommutative Khintchine inequalities \cite{LPKhintchine,HNVW} give
\[
 \norm{T}_\ga\asymp_t\max\left\{
 \norm{\Big(\sum_j A_j^*A_j\Big)^{1/2}}_{\Sh^t},\,
 \norm{\Big(\sum_j A_jA_j^*\Big)^{1/2}}_{\Sh^t}\right\}.
\]
For $1\le t\le2$, the corresponding expression is
\[
 \norm{T}_\ga\asymp_t\inf_{A_j=B_j+C_j}\left\{
 \norm{\Big(\sum_j B_j^*B_j\Big)^{1/2}}_{\Sh^t}
 +\norm{\Big(\sum_j C_jC_j^*\Big)^{1/2}}_{\Sh^t}\right\}.
\]
The row--column geometry replaces the scalar square function.
\item \textbf{UMD and stochastic integration.} In UMD spaces (unconditional martingale differences), radonification governs the Banach-valued It\^o isomorphism. For suitable adapted integrands $\Phi$ with associated integral operator $R_\Phi$ and cylindrical Brownian motion $W_{H_0}$, one has for $1<r<\infty$
\[
 \E\left\|\int_0^\tau\Phi\,dW_{H_0}\right\|_X^r
 \asymp_{r,X}\E\norm{R_\Phi}_{\ga(L^2(0,\tau;H_0),X)}^r
\]
(on real spaces, or by realification). See \cite{NVWStochastic}. UMD neither reduces general radonifying norms to lattice square functions nor alone guarantees critical restriction.
\end{itemize}
\end{gammaremark}

A simple example illustrates why the target geometry matters even for identical independent variables. For the coordinate inclusion $I_N:\ell^2_N\to\ell^t_N$,
\[
 \norm{I_N}_\ga\asymp_t N^{1/t}\quad(1\le t<\infty),\qquad
 \norm{I_N:\ell^2_N\to\ell^\infty_N}_\ga\asymp\sqrt{\log(N+1)}.
\]
For $t=2$, $\norm{I_N}_\ga=\sqrt N$ exactly; the maximum of $N$ Gaussian magnitudes explains the last estimate. Type and cotype quantify such differences uniformly over all vector families.
\subsection{Gaussian type, cotype and coefficient geometry}\label{sec:type-prelim}
The Gaussian type inequality \eqref{eq:type} and its optimal exponent were introduced in Section~1. The following properties will be useful for comparing the restriction formulation with other Banach-space geometries.

\begin{typeremark}
Type measures the upper cost of aggregating independent Gaussian contributions; see \cite{HNVW,KwapienGeometry,TJGeometry,RV}.
\begin{itemize}[leftmargin=1.25em,label=\textbullet,itemsep=1pt,topsep=2pt,parsep=0pt,partopsep=0pt]
\item \textbf{Monotonicity and attainment.} For $X\ne\{0\}$, $T_1(X)=1$ and $T_u(X)\le T_q(X)$ if $1\le u\le q\le2$. The type exponents form an initial interval, not necessarily closed.
\item \textbf{Equivalence and permanence.} Gaussian and Rademacher type (and real and circular complex conventions) are equivalent up to constants. Type passes to closed subspaces and quotients.
\item \textbf{Gaussian cotype.} Cotype $v$ ($2\le v<\infty$) reverses the type inequality:
\[
 \left(\sum_i\norm{x_i}_X^v\right)^{1/v}
 \le C_v(X)\left(\E\norm{\sum_i g_i x_i}_X^2\right)^{1/2}.
\]
\item \textbf{Duality.} Type $q>1$ of $X$ implies cotype $q'=q/(q-1)$ of $X^*$; the converse is not automatic.
\item \textbf{Operator and square-function form.} For every finite-rank $T:H\to X$ and orthonormal basis $(h_j)$ of $(\ker T)^\perp$,
\[
 C_v(X)^{-1}\left(\sum_j\norm{Th_j}_X^v\right)^{1/v}
 \le\norm T_\ga
 \le T_q(X)\left(\sum_j\norm{Th_j}_X^q\right)^{1/q}.
\]
In a finite-cotype function lattice, attained type $q$ is therefore equivalent to the upper estimate $\norm{(\sum_j|x_j|^2)^{1/2}}_X\lesssim(\sum_j\norm{x_j}_X^q)^{1/q}$. Lattice $q$-convexity implies this estimate when $1\le q\le2$, by pointwise $\ell^2\le\ell^q$; the type estimate itself is not the defining $q$-convexity inequality. In $L^t$, for $1\le t\le2$, one has $\norm{\mathcal S(x_j)}_t^t\le\sum_j\norm{x_j}_t^t$ by pointwise subadditivity. For $t\ge2$, Minkowski in $L^{t/2}$ gives $\norm{\mathcal S(x_j)}_t^2\le\sum_j\norm{x_j}_t^2$. These square-function inequalities explain the type $\min(t,2)$.
\item \textbf{Other geometric relationships.} Nontrivial type is equivalent to $K$-convexity (uniform boundedness of the first Gaussian-chaos projections on $L^2(\Omega_0;X)$). On such spaces the trace pairing identifies $\ga(H,X)^*$ with $\ga(H,X^*)$ up to equivalent norms. Fourier type $q$ implies Gaussian type $q$, but not conversely in general. Power-$q$ uniform smoothness ($1<q\le2$) implies martingale type $q$, hence Gaussian type $q$; UMD implies nontrivial type and finite cotype.
\item \textbf{Hilbertian geometry.} Nonzero Hilbert spaces have type and cotype $2$ with constant one. Kwapie\'n's theorem characterizes Hilbert-space isomorphism by simultaneous type and cotype $2$, not by type $2$ alone.
\item \textbf{Classical examples.} Standard infinite-dimensional $L^t$ and Schatten $\Sh^t$ ($1\le t<\infty$) have optimal attained type $\min(t,2)$ and cotype $\max(t,2)$, uniformly on finite sections (sharpness: disjoint unit vectors or diagonal matrix units). Thus $\ell^4$ has type $2$ and cotype $4$; $\ell^\infty$ has neither nontrivial type nor finite cotype. Gaussian type differs from Fourier type.
\end{itemize}
\end{typeremark}

The main theorem therefore applies to subspaces and quotients of type-$q_d$ spaces and to $L^t(Y)$ for $t\ge q_d$ and $Y$ of type $q_d$. For a compatible complex interpolation couple $(Y,H_0)$ with $H_0$ Hilbert, $[Y,H_0]_\theta$ has type $2/(2-\theta)$; the critical restriction estimate is consequently available for $\theta\ge d/(d+1)$. No Fourier-type-$q_d$ assumption is imposed: for example, $L^t$ for $t>2$ has Gaussian type two but Fourier type $t'$ \cite{RV,HNVW}.

\subsection{A probabilistic interpretation of restriction}\label{sec:probabilistic-prelim}
For any finite-rank $T:H\to X$, scalar Gaussian orthogonality and the dual formula for the Banach norm give the exact comparison
\[
\begin{aligned}
 \norm T_{\op}&=\sup_{\norm{x^*}\le1}\left(\E|x^*(G_T)|^2\right)^{1/2},\\
 \norm T_\ga&=\left(\E\sup_{\norm{x^*}\le1}|x^*(G_T)|^2\right)^{1/2}.
\end{aligned}
\]
The distinction is the order of expectation and the supremum: weak Gaussian control is ordinary operator boundedness, whereas strong Gaussian control tests the entire dual ball simultaneously. Indeed, scalar restriction applied to $x^*\circ f$ gives $\norm{T_f}_{\op}\le C_{p_d}(\C;S)\norm f_{L^{p_d}(X)}$ for every $X$, without a type hypothesis. The Banach-valued theorem upgrades this to the Gaussian norm. Moreover, the Gaussian Poincar\'e inequality, applied to the Lipschitz function $z\mapsto\norm{Tz}_X$ on the finite-dimensional initial Hilbert space, gives $\operatorname{Var}(\norm{G_T}_X)\le\norm T_{\op}^2$ \cite{LedouxConc}. Since $\norm T_\ga^2=(\E\norm{G_T}_X)^2+\operatorname{Var}(\norm{G_T}_X)$, the weak estimate already bounds the variance of the random norm; controlling its mean is the remaining issue.

This has a concrete interpretation for $S=\mathbb S^2$ with normalized surface measure. Choose an orthonormal basis $(h_j)$ of $H$ and define the scalar Gaussian field
\[
 Z_S(x)=\sum_{j\ge1}g_j\pair{h_j}{u_x},\qquad u_x(\omega)=e^{ix\cdot\omega},
\]
where the series converges in mean square at every $x$. Its covariance follows from Parseval and the Fourier transform of the spherical measure:
\[
 \E[Z_S(x)\overline{Z_S(y)}]
 =\int_{\mathbb S^2}e^{-i(x-y)\cdot\omega}\dd\sigma(\omega)
 =\frac{\sin|x-y|}{|x-y|},
\]
with value one on the diagonal. For finite-rank Schwartz $f$, dominated convergence in $L^2(\Omega_0;X)$ (using $\norm{Z_S(x)}_{L^2(\Omega_0)}=1$) gives $G_{T_f}=\int_{\R^3}f(x)Z_S(x)\dd x$ under the corresponding Gaussian realization. Hence
\[
 \boxed{\quad\norm{R_S f}_\ga=\left(\E\left\|\int_{\R^3}f(x)Z_S(x)\dd x\right\|_X^2\right)^{1/2}.\quad}
\]
The problem is thus to control integrated fluctuations of a correlated monochromatic Gaussian field in the coefficient space. Decay of correlations at widely separated points leads to the independent-sum necessary type test in Proposition~\ref{prop:necessary}; the curved covariance is retained in the full restriction estimate. This interpretation does not impose any additional probabilistic hypothesis on $X$.

\subsection{Extension, trace ideals and endpoint notation}\label{sec:operator-prelim}
Let $E=E_S$ be the extension operator, $Eh(x)=\int_S e^{ix\cdot\omega}h(\omega)\dd\sigma(\omega)$, and let $M_v$ denote multiplication by $v$. We use $\Sh^a$ for the ordinary Schatten class and $\Sh^{a,b}$ for its Lorentz refinement, to distinguish both from the hypersurface $S$. For a compact Hilbert-space operator $B$, with decreasing singular values $s_n(B)$, use the quasi-norm
\[
 \norm B_{\Sh^{a,b}}=\left(\sum_{n\ge1}\frac{(n^{1/a}s_n(B))^b}{n}\right)^{1/b},
 \qquad 0<a,b<\infty,
\]
with the supremum convention for $b=\infty$. In particular, $\Sh^{a,a}=\Sh^a$. The parameters $r,s,a,\alpha$ are those of \eqref{eq:parameters} in the critical case. We use the usual conjugate-exponent convention $1/p+1/p'=1$, and implicit constants may depend on the fixed hypersurface, dimension and indicated exponents, but not on the dimension of the coefficient space unless stated.

For $q>q_d$, finite-rank Gaussian lifting and the classical scalar Schatten bound give a convergent geometric series in the angular rank, with exponent $1/q-1/2-1/(2a)<0$. At equality that argument loses summability. Even Theorem~\ref{thm:scalar} is not the stronger global ideal $\Sh^{2a,q_d}$ that would suffice by summing singular-value blocks using type: $2s>q_d$. The endpoint proof instead uses where each spectral block carries energy in physical space.

\section{Rank separation by complementary mixed norms}\label{sec:rank}
For a finite-rank orthogonal projection $P$ on $H$, write
\[
 F_P(x)=\norm{Pu_x}_H^2=\sum_{i=1}^{\rank P}|Eh_i(-x)|^2,
\]
where $(h_i)$ is an orthonormal basis of the range. Then $0\le F_P\le1$ and the orthonormal restriction estimate gives $\norm{F_P}_r\lesssim (\rank P)^\alpha$. We need a quantitative separation of differently ranked densities, not a spatial separation of their supports.

\begin{theorem}\label{thm:rank}
With $r,\alpha$ as in \eqref{eq:parameters}, put
\[
 \delta=\frac{2}{(d+1)(3d+1)}.
\]
For finite-rank projections $P,Q$ with positive ranks $D\le L$,
\begin{equation}\label{eq:rank}
 \int_{\R^d}(F_P F_Q)^{r/2}\dd x
 \lesssim_S
 \left[D^\alpha L^\alpha(D/L)^\delta\right]^{r/2}.
\end{equation}
The projections need not be mutually orthogonal. In dimension three at $p=4/3$, the estimate is $\int F_PF_Q\lesssim_S D^{4/5}L^{7/10}$.
\end{theorem}
The gain is not claimed to be optimal. A positive gain is sufficient to construct the physical allocation in Theorem~\ref{thm:main} and obtain Theorem~\ref{thm:scalar}. The proof only uses strict interior mixed-norm orthonormal Strichartz estimates.

Write $m=d-1$, so $r=(m+2)/m$. On a sufficiently small graph patch use coordinates $(t,y)\in\R\times\R^m$ and the localized propagator
\[
 U(t)h(y)=\int e^{i(y\cdot\xi+t\phi(\xi))}\chi(\xi)h(\xi)\dd\xi,
\]
where $\chi$ is smooth and compactly supported and $D^2\phi$ is nondegenerate on the patch.

\begin{lemma}\label{lem:graph}
Let $D$ be a positive contraction of finite trace $N$ on $L^2(\R^m)$, and denote by $F(t,y)$ its extension density (the sum of $|U(t)h_i(y)|^2$ weighted by the eigenvalues of $D$). Put $b_0=m/2$ and $b_1=m/2-1/3>0$. Then $\norm F_\infty\lesssim1$, $\norm F_{L_t^\infty L_y^1}\lesssim N$, and for $b=b_0,b_1$,
\begin{equation}\label{eq:mixed}
 \norm F_{L_t^{2(1+b)/m} L_y^{(1+b)/b}}
 \lesssim N^{1-1/[2(1+b)]}.
\end{equation}
\end{lemma}
\begin{proof}
The first bound follows from $0\le D\le I$ and the $L^2$ norm of the graph evaluation vector; the energy bound follows by Plancherel. The kernel of $U(t)U(s)^*$ is bounded by $C|t-s|^{-m/2}$ by uniform stationary phase on the patch, with nonstationary phase outside the gradient image and a bounded kernel estimate for small time differences.

We use the standard analytic-family trace-ideal argument \cite{FLLS,FS}. For bounded compactly supported nonnegative $W$ use
\[
 \mathscr T_z(t,s)=\frac{(t-s)_+^z}{\Gamma(z+1)}U(t)U(s)^*,\qquad
 M_{W^{z+1}}\mathscr T_z M_{W^{z+1}},
\]
with $e^{-\varepsilon(t-s)}$ inserted for positive time and powers of $W$ taken as zero on its zero set. The normalized power is understood as an analytic distribution. On $\Re z=-1$, the multiplier in $(t,y)$ is, up to Fourier normalization, $|\chi(\xi)|^2(\varepsilon+i(\tau-\phi(\xi)))^{-i\Im z}$. Its $L^2$ operator norm is $O(e^{C|\Im z|})$, uniformly in $\varepsilon>0$, and the multiplication factors are contractions.

On $\Re z=b$, the squared Hilbert--Schmidt norm of the weighted family is bounded by
\[
 C_z\iint |t-s|^{2b-m}A(t)A(s)\dd t\dd s,
 \qquad A(t)=\int W(t,y)^{2(1+b)}\dd y.
\]
Set $\eta=1+b-m/2$. For $b=b_1$, the kernel is $|t-s|^{-2/3}$ and the one-dimensional Hardy--Littlewood--Sobolev inequality bounds the integral by $C\norm A_{1/\eta}^2$ ($\eta=2/3$). For $b=b_0$ it is simply $\norm A_1^2$. Interpolation in the strip $-1\le\Re z\le b$ at $z=0$ yields
\[
 \norm{M_W\mathscr T_0 M_W}_{\Sh^{2(1+b)}}
 \lesssim \norm W_{L_t^{2(1+b)/\eta} L_y^{2(1+b)}}^2.
\]
One can use bounded step weights first; exponential vertical growth is absorbed by the standard Gaussian damping in analytic interpolation. Add the negative-time family, then let $\varepsilon\downarrow0$. On the compact support the bounded kernels at $z=0$ converge in Hilbert--Schmidt norm, hence also in the indicated Schatten norms. The nonzero spectrum of $M_WUU^*M_W$ is that of $U^*M_{W^2}U$. Thus for $V=W^2\ge0$,
\[
 \norm{U^*M_VU}_{\Sh^{2(1+b)}}
 \lesssim \norm V_{L_t^{(1+b)/\eta}L_y^{1+b}}.
\]
Trace duality, using $\norm D_{\Sh^{[2(1+b)]'}}\le N^{1-1/[2(1+b)]}$, gives \eqref{eq:mixed}. The passage from bounded compactly supported weights to the full dual mixed norm is by density (all these dual exponents are finite). This argument is valid for $m=1$, since $b_1=1/6>0$; it makes no endpoint-in-time assertion.
\end{proof}

\begin{proof}[Proof of Theorem~\ref{thm:rank}]
Cover $S$ by finitely many small smooth patches and use smooth localizing functions forming a partition of unity. For each pair of patches choose a common transverse axis: after a possible change of sign, the bisector of the two central normals is transverse to both. Smallness of the patches preserves this property. Both graph phases have nondegenerate Hessians. The graph isometry incorporates the smooth density and the cutoff into the amplitude. For patches at a boundary, extend the phase and the smooth amplitude to a small open graph neighborhood and extend the compressed input by zero; nondegeneracy persists after shrinking. The compressed projection is a positive contraction with trace no larger than its original rank, so Lemma~\ref{lem:graph} applies without assuming orthogonality of truncated angular functions.

Taking $b=b_0$ in \eqref{eq:mixed} gives the isotropic $L^r$ estimate with rank exponent $\alpha=d/(d+1)$. Write $(A_-,B_-)$ for the time and space exponents at $b=b_1$. Its rank exponent is $\alpha-\delta$. Interpolate the isotropic estimate with the energy estimate, with parameter $\vartheta=2-(m+2)/(2(1+b_1))$ on the isotropic estimate. Since $0<\vartheta<1$, this gives a complementary mixed pair $(A_+,B_+)$, with rank exponent $\alpha+\delta$, satisfying
\[
 \frac1{A_+}+\frac1{A_-}=\frac2r,\qquad
 \frac1{B_+}+\frac1{B_-}=\frac2r.
\]
For example, when $d=3$ the pairs are $(5/2,5/3)$ and $(5/3,5/2)$.

Apply the plus estimate to the smaller rank and the minus estimate to the larger rank. Mixed H\"older applied to the two $r/2$ powers gives
\[
 \int (F_{P,\kappa}F_{Q,\kappa'})^{r/2}\dd x
 \lesssim [D^{\alpha+\delta}L^{\alpha-\delta}]^{r/2}.
\]
Here the reciprocal exponents for the two powers sum to one in both variables. The finite patch cover and the pointwise inequality $F_P(-x)\lesssim\sum_\kappa F_{P,\kappa}(x)$ (and similarly for $Q$) give \eqref{eq:rank}. This last summation is valid also when $r/2<1$, by the elementary finite-sum power inequality. The ordered power bound with the exponent $\alpha+\delta$ assigned to the first projection is valid without any rank-order assumption: it follows by applying the plus estimate to that projection. The rank-order assumption is needed only to interpret the resulting factor as a decay. Thus the ordered bound can also be used with ranks replaced by upper bounds, since both exponents are strictly positive.
\end{proof}

\section{Gaussian lifting with a single type budget}\label{sec:lift}
Let $(\Omega,\mu)$ be a measure space. For $F\in L^2(\Omega;X)$ write $A_F b=\int bF\dd\mu$ on $L^2(\Omega)$. The following formulation, using the actual dual of the Gaussian norm, avoids paying for the type constant twice.

\begin{lemma}\label{lem:lift}
Let $1<q<2$, $\beta=1/q-1/2$, and let a finite-dimensional Hilbert space $H_0$ be the orthogonal sum of $H_j$ with projections $P_j$. Let $\mathcal L$ be a linear functional of norm at most one on $\ga(H_0,X)$. There exist numbers $b_j\ge0$ such that
\begin{equation}\label{eq:dualbudget}
 \left(\sum_j b_j^{q'}\right)^{1/q'}\le T_q(X).
\end{equation}
For each $j$, every $B:H_0\to L^2(\Omega)$ satisfying $B=BP_j$ obeys
\begin{align}
 |\mathcal L(A_F B)|&\lesssim b_j (\rank B)^\beta\norm F_2\norm B_{\op},\label{eq:lift}\\
 |\mathcal L(A_F B)|&\lesssim_q b_j\norm F_2\norm B_{\Sh^2}^{2\beta}\norm B_{\op}^{1-2\beta}.\label{eq:lift2}
\end{align}
The constants are independent of the number and dimensions of the blocks.
\end{lemma}
\begin{proof}
In an orthonormal basis $(h_i)$ of $H_0$ write $\mathcal L(T)=\sum_i\varphi_i(Th_i)$ with $\varphi_i\in X^*$. Let $Uz=\sum_i\pair{h_i}{z}\varphi_i$, a conjugate-linear map to $X^*$. For any finite Bessel family $(z_i)$, meaning $\sum_i z_i\otimes z_i^*\preceq I$, the Gaussian ideal property and \eqref{eq:type} give
\[
 \left|\sum_i(Uz_i)(x_i)\right|
 \le\left\|\sum_i\pair{\,\cdot\,}{z_i}x_i\right\|_\ga
 \le T_q(X)\left(\sum_i\norm{x_i}_X^q\right)^{1/q}.
\]
Taking the dual supremum yields $\pi_{q',2}(U)\le T_q(X)$, where $\pi_{u,2}$ denotes the absolutely $(u,2)$-summing norm, here computed on Bessel families in the Hilbert domain (conjugation does not change the norm). Set $b_j=\pi_{q',2}(U|_{H_j})$. Since the union of Bessel families supported in mutually orthogonal $H_j$ remains Bessel, near-maximizing families in each block can be concatenated. Taking their suprema gives \eqref{eq:dualbudget}. This step uses the \emph{same} functional $\mathcal L$ in all blocks.

Compress to $(\ker B)^\perp\subset H_j$ of dimension $n=\rank B$. The Tomczak--Jaegermann finite-rank summing theorem \cite[Theorem~1]{TJ} bounds $\pi_2$ by a universal constant times the $n$-vector testing norm, and finite-dimensional H\"older bounds the latter by $n^\beta\pi_{q',2}$. To apply the theorem to a conjugate-linear map, first identify the conjugate Hilbert domain; alternatively use its underlying real map, with rank at most $2n$. A real weak-$\ell^2$ bound controls the complex weak-$\ell^2$ norm up to $\sqrt2$ by separating real and imaginary parts. Thus the finite-rank estimate is valid with an absolute change in constant. Thus the compressed $U$ has $\pi_2\lesssim n^\beta b_j$. Write $Bh(x)=\pair h{z(x)}$ in the compressed space. The summing definition gives
\[
 \left(\int\norm{Uz(x)}^2\dd\mu(x)\right)^{1/2}
 \le\pi_2(U|_{(\ker B)^\perp})\norm B_{\op}.
\]
For simple $z$ this follows by inserting square roots of cell measures; $L^2$ approximation proves it in general. Cauchy--Schwarz in physical space proves \eqref{eq:lift}.

For \eqref{eq:lift2}, decompose $B$ into dyadic singular-value rank blocks. All their right subspaces lie in $H_j$, so each summing norm is bounded by the same $b_j$. By \eqref{eq:lift} and the singular value bound $s_n(B)\le\min(\norm B_{\op},n^{-1/2}\norm B_{\Sh^2})$, we obtain
\[
 |\mathcal L(A_FB)|\lesssim b_j\norm F_2
 \sum_{k\ge0}2^{k\beta}s_{2^k}(B)
 \lesssim_q b_j\norm F_2\norm B_{\Sh^2}^{2\beta}\norm B_{\op}^{1-2\beta}.
\]
The last sum splits at rank comparable to $(\norm B_{\Sh^2}/\norm B_{\op})^2$, and converges since $0<\beta<1/2$; the zero operator is trivial. This proves both claims without identifying the full Gaussian dual with a Gaussian ideal on $X^*$.
\end{proof}

\section{Proof of the critical estimates}\label{sec:endpoint}
We prove both critical estimates directly in continuous physical space, with $p=p_d$ and the parameters \eqref{eq:parameters}. Write $E_-h(x)=\pair h{u_x}=Eh(-x)$. For a bounded compactly supported weight $w\ge0$, define
\[
 B=M_{\sqrt w}E_-,\qquad C=B^*B=\int w(x)u_x\otimes u_x^*\dd x.
\]
Here $B$ is Hilbert--Schmidt. Let $\lambda_n$ be the positive eigenvalues of $C$ in decreasing order. For $j\ge0$ put $D_j=2^j$ and let $P_j$ project onto eigenvectors of indices $D_j,\ldots,2D_j-1$, truncated at the last positive eigenvalue if necessary. Put
\begin{equation}\label{eq:fj_tj}
 f_j=D_j^{-\alpha}F_{P_j},\qquad t_j=D_j^{1/a}\lambda_{D_j}.
\end{equation}
For $j\le l$, Theorem~\ref{thm:rank} in its ordered power form and $\rank P_j\le D_j$, $\rank P_l\le D_l$ give
\begin{equation}\label{eq:decay}
 \int(f_j f_l)^{r/2}\dd x\lesssim 2^{-\delta r|j-l|/2}.
\end{equation}
The exponents $\alpha\pm\delta$ are positive. Thus the estimate holds for truncated blocks as well; the actual ranks may always be replaced by their dyadic upper bounds.

\subsection*{Dominant-density allocation and spectral budget}
Use any finite initial segment of these blocks, with the number of blocks arbitrary. Partition $\R^d$ into measurable cells $A_l$ by assigning each point to a largest $f_l$ (choose the least index for a tie). If $k$ and $l$ are in this segment, then
\begin{equation}\label{eq:allocate}
 \norm{\one_{A_l}f_j}_r^r\le\int_{A_l}(f_jf_l)^{r/2}\dd x
 \lesssim 2^{-\delta r|j-l|/2}.
\end{equation}
Write $m_l=\int_{A_l}w^s$, so $\sum_lm_l=\norm w_s^s$. By H\"older on each cell and \eqref{eq:allocate},
\[
 \langle w,f_j\rangle\lesssim\sum_l2^{-\delta|j-l|/2}m_l^{1/s}.
\]
Discrete Young's inequality therefore gives $\norm{(\langle w,f_j\rangle)_j}_{\ell^s}\lesssim\norm w_s$.
Moreover
\[
 \langle w,f_j\rangle=D_j^{-\alpha}\tr(CP_j),\qquad
 t_j\lesssim\langle w,f_{j-1}\rangle\ (j\ge1),
\]
by the preceding full rank block, with $t_0=\langle w,f_0\rangle$. Uniformly in the segment we obtain
\begin{equation}\label{eq:budget}
 \boxed{\quad\norm t_{\ell^s}\lesssim_S\norm w_s.\quad}
\end{equation}
The partition may change with the finite segment. Nevertheless the eigenvalue numbers $t_j$ do not change and the estimate of their partial $\ell^s$ sums is uniform; their monotone limit therefore satisfies the same bound. The dyadic characterization of Lorentz sequence norms gives $\norm C_{\Sh^{a,s}}\asymp\norm t_{\ell^s}$, and squaring singular values gives $\norm{M_{\sqrt w}E_-}_{\Sh^{2a,2s}}=\norm C_{\Sh^{a,s}}^{1/2}$. Approximating $v$ in $L^{2s}$ by bounded compactly supported multipliers extends the bound to all such $v$. The ideal is complete with an equivalent norm because $2a,2s>1$; scalar restriction (or the bound itself on differences) identifies the limit with the multiplication operator on the extension. Reflection and multiplication by a complex phase preserve singular values. This proves the upper bound in Theorem~\ref{thm:scalar}.

\subsection*{Local dual lifting and the critical summation}
Let $f$ be bounded, compactly supported and finite-rank, and normalize $\norm f_p=1$. Put
\[
 w=\norm f_X^{2-p},\qquad F=w^{-1/2}f,
\]
with $F=0$ at zeros of $w$. Then $T_f=A_FB$, $\norm F_X^2=\norm f_X^p=w^s$, and $\int w^s=1$. On a finite initial spectral segment $H_0$, choose an arbitrary norm-one functional $\mathcal L$ on $\ga(H_0,X)$. Apply Lemma~\ref{lem:lift} with $q=q_d=2a/(a+1)$, so $\beta=1/(2a)$. For the same allocation cells, $m_l=\int_{A_l}w^s=\norm{\one_{A_l}F}_2^2$ and $\sum_lm_l=1$. With $B_{jl}=\one_{A_l}BP_j$, H\"older and \eqref{eq:allocate} give
\begin{align*}
 \norm{B_{jl}}_{\op}^2&\le\lambda_{D_j},\\
 \norm{B_{jl}}_{\Sh^2}^2&=D_j^\alpha\int_{A_l}wf_j\dd x
 \lesssim D_j^\alpha m_l^{1/s}2^{-\delta|j-l|/2}.
\end{align*}
By \eqref{eq:lift2}, the cost of each interaction tested against this functional is at most
\begin{align}
 |\mathcal L(A_{\one_{A_l}F}B_{jl})|
 &\lesssim b_j m_l^{1/2}
 (D_j^\alpha m_l^{1/s}2^{-\delta|j-l|/2})^\beta
 \lambda_{D_j}^{(1-2\beta)/2}\notag\\
 &= C_S b_j\,t_j^{\alpha/2}m_l^{1/2+\beta/s}
 2^{-\delta\beta|j-l|/2}.\label{eq:local}
\end{align}
The dimension powers cancel because $\alpha=1-2\beta$ and $1/a=2\beta$. Set $c_n=2^{-\delta\beta |n|/2}$, a summable convolution kernel, and $\kappa=1/2+\beta/s$. By \eqref{eq:budget}, the sequences $t^{\alpha/2}$ and $c*m^\kappa$ are bounded in $\ell^{2s/\alpha}$ and $\ell^{1/\kappa}$ respectively. Their product belongs to $\ell^p$, by the exact identity
\begin{equation}\label{eq:sum}
 \frac{\alpha}{2s}+\kappa=\frac12+\frac1{2s}=\frac1p.
\end{equation}
Since $p\le q_d$, this product also belongs to $\ell^{q_d}$ with the same bound. Sum \eqref{eq:local} first over $l$ and then over $j$, and use the common functional budget \eqref{eq:dualbudget}. We get
\[
 \left|\mathcal L\left(T_f|_{H_0}\right)\right|
 \lesssim_S\norm b_{\ell^{q_d'}}
 \norm{t^{\alpha/2}(c*m^\kappa)}_{\ell^{q_d}}
 \lesssim_S T_{q_d}(X).
\]
Taking the supremum over $\mathcal L$ yields the Gaussian norm bound for every finite initial segment. As the segments exhaust the support of $C$, their projections converge strongly to that support projection. The finite-rank operator $T_f$ vanishes on $\ker C$, so its compressions converge in the Gaussian norm by the finite rank-one representation. Homogeneity and density now give $C_{p_d}(X;S)\lesssim_S T_{q_d}(X)$. Monotonicity of type proves sufficiency for $q\ge q_d$. This proves the positive part of Theorem~\ref{thm:main}.

\begin{remark}
The critical estimate uses both the spectral $\ell^s$ budget and the disjoint physical $\ell^1$ budget. A global singular-value estimate would discard the allocation. The common functional and the concatenation of Bessel families in Lemma~\ref{lem:lift} avoid multiplying two separate type constants. At $d=3$, $p=4/3$, the exponents in \eqref{eq:local} are $t_j^{3/8}$ and $m_l^{9/16}$, and \eqref{eq:sum} reads $3/16+9/16=3/4$.
\end{remark}

\section{Sharpness: a common angular compression}\label{sec:sharp}
All lower bounds can be obtained from a single elementary angular approximation. In the argument below we use continuous physical inputs, not a lattice realization.

\begin{lemma}\label{lem:compress}
For $R\ge2$ there is an orthogonal projection $P_R$ on $H$ such that
\begin{equation}\label{eq:compress}
 \rank P_R\lesssim_S R^{d-1},\qquad \norm{P_Ru_x}_H\ge1/2\quad (|x|\le R).
\end{equation}
Also $\norm{\one_{B(0,R)}E_-}_{2\to2}\lesssim_S R^{1/2}$.
\end{lemma}
\begin{proof}
Partition $S$ into $O_S(R^{d-1})$ measurable cells of diameter at most $c/R$ using a finite smooth chart cover. Discard null cells and project onto functions constant on the cells. The oscillation of $u_x$ is at most $c$ on each cell for $|x|\le R$, so $\norm{(I-P_R)u_x}_H\le c$ by the normalization of measure. This proves \eqref{eq:compress}. For the local energy bound, use the finite graph cover, Plancherel in the $d-1$ transverse coordinates at each longitudinal coordinate, and integrate that coordinate over an interval of length $2R$. Sum the finite localized estimates.
\end{proof}

\subsection*{Universal failure below the critical type}
Fix $p=p_d$ and $1\le q<q_d$. Put $\theta=2-2/q$ and $v_x=P_Ru_x$ for $x\in U_R=B(0,R)$. Let $H_R$ be the span of these vectors, a finite-dimensional Hilbert space of dimension $n_R\lesssim R^{d-1}$. Let $Y_R$ have unit ball the closed absolutely convex hull of the $v_x$ in $H_R$. This is a norm since they span $H_R$. Define $X_R=[Y_R,H_R]_\theta$ (take $Y_R$ at $\theta=0$). The Gaussian summation operator interpolates from type one to type two \cite{BL,HNVW}, so $\sup_R T_q(X_R)<\infty$. Each $v_x$ has $X_R$ norm at most one.

Take $f_R(x)=\one_{U_R}(x)v_x$, a finite-rank input with $\norm{f_R}_p\le |U_R|^{1/p}$. The compression of $T_{f_R}$ to $H_R$ is the positive Hilbert-space operator
\[
 D_R=\int_{U_R}v_x\otimes v_x^*\dd x,
 \qquad \tr D_R\gtrsim R^d.
\]
It remains to bound the Gaussian dual norm. For a standard Gaussian $g$ in $H_R$,
\[
 \norm g_{Y_R^*}=\sup_{x\in U_R}|\pair{g}{v_x}|,
 \qquad (\E\norm g_{H_R}^2)^{1/2}=\sqrt{n_R}.
\]
The map $x\mapsto v_x$ is uniformly Lipschitz in $H$ since $S$ is compact. A mesh of $U_R$ of size $R^{-d}$ has polynomial cardinality in $R$; approximating any $x$ by the mesh costs at most $C_S R^{-d}\norm g_H$. On the mesh each Gaussian pairing has variance at most one, so integration of the Gaussian union bound gives $(\E\norm g_{Y_R^*}^2)^{1/2}\lesssim_S\sqrt{\log R}$. Interpolation of the linear functional induced by $g$ and H\"older in probability now yield
\[
 (\E\norm g_{X_R^*}^2)^{1/2}\lesssim_S
 (\log R)^{(1-\theta)/2}R^{(d-1)\theta/2}.
\]
The direct Gaussian trace pairing gives
\[
 \tr D_R=\E\pair{D_Rg}{g}\le\norm{D_R}_{\ga(H_R,X_R)}(\E\norm g_{X_R^*}^2)^{1/2}.
\]
By the ideal property, $\norm{T_{f_R}}_\ga\ge\norm{D_R}_\ga$. Thus
\begin{equation}\label{eq:negative}
 C_p(X_R;S)\gtrsim_S
 \frac{R^{d/p'-(d-1)\theta/2}}{(\log R)^{(1-\theta)/2}}\longrightarrow\infty.
\end{equation}
The exponent is positive precisely when $q<q_d$, since it equals $(d-1)(1/q-1/q_d)$. The finite-rank input is admissible by bounded compact support and approximation in both $L^1$ and $L^p$ if one starts from Schwartz functions. The $\ell^q$-sum of a sequence of these finite-dimensional spaces has attained type $q$ with uniform constant by Minkowski and Gaussian moment equivalence, and would bound their individual restriction constants if it were positive. This proves failure in a single separable space. This proves sharpness of the critical type threshold.

\subsection*{Optimal linear dependence on the type constant}
We give a second use of Lemma~\ref{lem:compress}. On the full range $H_R=\operatorname{ran}P_R$, choose a fixed small $\varepsilon$-net $\mathcal N_R$ in the Hilbert unit sphere, of cardinality at most $\exp(C_{S,\varepsilon}R^{d-1})$. For each $h\in\mathcal N_R$ define
\[
 f_h(x)=\one_{U_R}(x)\frac{\overline{E_-h(x)}}{|E_-h(x)|},
\]
with zero at zeros. Regard $f=(f_h)_h$ as an $\ell^\infty_{|\mathcal N_R|}$-valued input; $\norm f_p\le |U_R|^{1/p}$. For a standard Gaussian $g$ in $H_R$, \eqref{eq:compress} implies $\E\int_{U_R}|E_-g(x)|\dd x\gtrsim R^d$. For $g\ne0$, take $h$ within $\varepsilon$ of $g/\norm g_H$. Then
\[
 \max_{h'\in\mathcal N_R}|T_{f_{h'}}g|
 \ge \int_{U_R}|E_-g|\dd x-2\varepsilon\norm g_H\norm{\one_{U_R}E_-}_{2\to1}.
\]
Indeed $T_{f_h}h=\int_{U_R}|E_-h|\dd x$, and both the change of this integral and the change of the pairing with $f_h$ cost at most the $L^1$ norm of the extension difference. Lemma~\ref{lem:compress} gives $\norm{\one_{U_R}E_-}_{2\to1}\lesssim R^{(d+1)/2}$ and $\E\norm g_H\lesssim R^{(d-1)/2}$. Choose $\varepsilon$ sufficiently small to absorb the expected loss. The restriction norm dominates the expected maximum on this Gaussian compression, so
\[
 C_p(\ell^\infty_{|\mathcal N_R|};S)\gtrsim R^{d/p'}.
\]
Choose $R\asymp(\log J)^{1/(d-1)}$ with sufficiently small fixed prefactor for large $J$, and embed the net-indexed space isometrically in $\ell^\infty_J$. This proves the lower bound $(1+\log J)^{d/((d-1)p')}$.

For $1<q<2$, the standard finite maximum estimate gives $T_q(\ell^\infty_J)\lesssim_q(1+\log J)^{1-1/q}$. For clarity, split a family of vectors in order of decreasing norms at the first $k\asymp1+\log J$: the first part is bounded by $k^{1-1/q}$ times the $\ell^q$ norm of the vector norms. The tail has Gaussian maximum bounded by $C\sqrt{1+\log J}$ times its $\ell^2$ norm, which is at most $C_q k^{1/2-1/q}$ times the original $\ell^q$ norm. Conversely, use all sign choices on $k=\lfloor\log_2 J\rfloor$ coordinates of the Gaussian input: the $k$ vectors each have norm one, and their Gaussian maximum is at least $\sum_{i=1}^k|\Re g_i|$. This proves the matching type lower bound (small $J$ are harmless). At $q=q_d$,
\[
 \frac{d}{(d-1)p'}=1-\frac1{q_d}.
\]
The upper estimate just proved in Section~\ref{sec:endpoint} and these lower bounds give \eqref{eq:maxmain}. In particular no universal estimate at $q_d$ can replace the linear type factor by a sublinear power. This is independent of the phase-hull sharpness argument for the type threshold.

\subsection*{Optimality of the scalar secondary index}
Let $D_R=E_-^*M_{\one_{U_R}}E_-$. Lemma~\ref{lem:compress} gives $\norm{D_R}_{\op}\lesssim R$ and
\[
 \tr(P_RD_RP_R)=\int_{U_R}\norm{P_Ru_x}_H^2\dd x\gtrsim R^d,
 \qquad \rank P_R\lesssim R^{d-1}.
\]
Hence at least $c_S R^{d-1}$ eigenvalues of the compression are at least $c'_S R$ (otherwise the trace would be too small). By min--max this lower bound holds for the corresponding eigenvalues of $D_R$ itself. Choose $J$ disjoint balls $U_j$ of radii $R_j$ increasing sufficiently fast that the integer intervals $[n_j/2,n_j]$, $n_j=\lfloor c_S R_j^{d-1}\rfloor$, are disjoint. Put
\[
 w_J=J^{-1/s}\sum_{j=1}^J R_j^{-d/s}\one_{U_j}.
\]
Then $\norm{w_J}_s\asymp1$. Translation acts by a unitary on the angular covariance; positivity and the single-ball lower bound give
\[
 \lambda_n(E_-^*M_{w_J}E_-)\gtrsim J^{-1/s}R_j^{1-d/s},
 \qquad n_j/2\le n\le n_j.
\]
The identity $(d-1)/a=d/s-1$ makes each such interval contribute $\gtrsim J^{-b/s}$ to the $b$-th power of the $\Sh^{a,b}$ quasi-norm. For $0<b<s$ it follows that this norm is $\gtrsim J^{1/b-1/s}$, unbounded as $J\to\infty$. Taking $v_J=\sqrt{w_J}$ proves failure of the estimate for $M_vE$ with secondary index below $2s$. The positive estimates with larger index follow by Lorentz inclusions (or the dyadic characterization). This completes Theorem~\ref{thm:scalar}.

\section{The full range below the Stein--Tomas exponent}\label{sec:general-range}
The endpoint argument also determines the universal type threshold for every smaller physical exponent. We state the full result here, after the critical theorem and its proof. No new geometric estimate is needed.

\begin{theorem}\label{thm:range}
Let $d\ge2$, $S$ be as in Theorem~\ref{thm:main}, and $1\le p,q\le2$. Then the following conditions are equivalent:
\begin{enumerate}[label=\textup{(\roman*)}]
\item $\displaystyle 1\le p\le\min\left\{p_d,\frac{dq}{d-1+q}\right\}$;
\item every complex Banach space of attained Gaussian type $q$ satisfies $C_p(X;S)<\infty$.
\end{enumerate}
For $1<p\le p_d$, define
\begin{equation}\label{eq:qc}
 q_c(p)=\frac{(d-1)p}{d-p}.
\end{equation}
Then $C_p(X;S)\le C_{S,p} T_{q_c(p)}(X)$ when $T_{q_c(p)}(X)<\infty$. For $q<q_c(p)$ the restriction constants are unbounded on finite-dimensional spaces of uniformly bounded type-$q$ constants, and restriction fails on a separable space of attained type $q$. The linear type dependence is optimal: for $J\ge2$,
\begin{equation}\label{eq:maxmain-general}
 C_p(\ell^\infty_J;S)\asymp_{S,p}
 T_{q_c(p)}(\ell^\infty_J)\asymp_{d,p}(1+\log J)^{1-1/q_c(p)}.
\end{equation}
\end{theorem}

The scalar trace-ideal result has the corresponding generalization. In this section put, for $1<p\le p_d$,
\begin{equation}\label{eq:general-parameters}
 r=\frac{p'}2,\qquad s=r'=\frac{p}{2-p},\qquad
 a=\frac{(d-1)p}{2d-(d+1)p},\qquad \alpha=1-\frac1a.
\end{equation}
These values coincide with \eqref{eq:parameters} at $p=p_d$.

\begin{theorem}\label{thm:scalar-general}
For $1<p\le p_d$ and $v\in L^{2s}(\R^d)$, with $a,s$ given by \eqref{eq:general-parameters},
\begin{equation}\label{eq:scalar-general}
 \norm{M_v E_S}_{\Sh^{2a,2s}}\le C_{S,p}\norm v_{2s}.
\end{equation}
The corresponding estimate in $\Sh^{2a,b}$ holds if and only if $b\ge2s$. Equivalently, $\norm{E_S^*M_w E_S}_{\Sh^{a,s}}\lesssim_{S,p}\norm w_s$ for $w\ge0$, with optimal secondary index $s$. By trace duality this yields the orthonormal-density estimate
\[
 \left\|\sum_i\nu_i |Eh_i|^2\right\|_r
 \lesssim_{S,p}\norm{\nu}_{\ell^{a',s'}},
\]
for orthonormal $(h_i)$ and finitely supported coefficients, with equivalent Lorentz norms understood.
\end{theorem}

\begin{proof}[Proof of the two generalizations]
The case $p=1$ in Theorem~\ref{thm:range} is immediate from the rank-one integral and $\norm{u_x}_H=1$. We now take $1<p\le p_d$. Write $r_0=(d+1)/(d-1)$, $\alpha_0=d/(d+1)$ and $\delta_0=2/[(d+1)(3d+1)]$ for the endpoint parameters. For the new parameters in \eqref{eq:general-parameters},
\[
 \rho=\frac{r_0}{r}\le1,\qquad \alpha=\rho\alpha_0,\qquad \delta=\rho\delta_0.
\]
Since $0\le F_P,F_Q\le1$, Theorem~\ref{thm:rank} directly gives
\begin{align*}
 \int(F_PF_Q)^{r/2}\dd x
 &\le\int(F_PF_Q)^{r_0/2}\dd x\\
 &\lesssim_S [D^{\alpha_0+\delta_0}L^{\alpha_0-\delta_0}]^{r_0/2}
 =[D^{\alpha+\delta}L^{\alpha-\delta}]^{r/2}.
\end{align*}
The ordered power bound remains valid, including truncated projections, and the new exponents $\alpha\pm\delta$ are positive. Thus the normalized density estimates \eqref{eq:fj_tj}--\eqref{eq:decay} and the dominant-density partition \eqref{eq:allocate} hold with the parameters \eqref{eq:general-parameters}. Their proof uses only the ordered power bound. H\"older, the preceding full rank block, and discrete Young's inequality give exactly \eqref{eq:budget}, namely $\norm t_{\ell^s}\lesssim_{S,p}\norm w_s$. The finite-segment limit and the singular-value argument from Section~\ref{sec:endpoint} now give \eqref{eq:scalar-general}.

For the restriction estimate let $q=q_c(p)$. The relations needed in the proof of \eqref{eq:local} are unchanged:
\[
 q=\frac{2a}{a+1},\qquad \beta=\frac1q-\frac12=\frac1{2a},\qquad
 \alpha=1-2\beta,\qquad
 \frac1p=\frac12+\frac1{2s},\qquad p\le q.
\]
Normalize $\norm f_p=1$, take $w=\norm f_X^{2-p}$ and $F=w^{-1/2}f$ on the support of $f$, and apply Lemma~\ref{lem:lift} to the same localized operators $B_{jl}$ as in Section~\ref{sec:endpoint}. The common functional budget is $\norm b_{\ell^{q'}}\le T_q(X)$, and \eqref{eq:local} becomes
\[
 |\mathcal L(A_{\one_{A_l}F}B_{jl})|
 \lesssim_{S,p} b_j t_j^{\alpha/2}m_l^{1/2+\beta/s}
 2^{-\delta\beta|j-l|/2}.
\]
The product of the two sequences in \eqref{eq:sum} lies in $\ell^p\subseteq\ell^q$ with uniform norm, because $\alpha/(2s)+1/2+\beta/s=1/p$, $\norm t_{\ell^s}\lesssim1$, and $\sum_l m_l=1$. Summing against the common functional and taking the finite-segment limit proves $C_p(X;S)\lesssim_{S,p}T_{q_c(p)}(X)$. Monotonicity in type and elementary rearrangement of $q\ge q_c(p)$ give the stated universal sufficient range.

For sharpness the angular compression of Lemma~\ref{lem:compress} is independent of $p$. In the phase-hull construction of Section~\ref{sec:sharp} the input budget becomes $|U_R|^{1/p}$ for the present $p$, while the trace and dual Gaussian bounds are unchanged. Hence \eqref{eq:negative}, evaluated at the new $p$, gives
\[
 C_p(X_R;S)\gtrsim_{S,p}
 \frac{R^{d/p'-(d-1)\theta/2}}{(\log R)^{(1-\theta)/2}},
 \qquad \theta=2-2/q.
\]
The exponent is $(d-1)(1/q-1/q_c(p))$, positive exactly when $q<q_c(p)$. The same $\ell^q$-sum gives a separable counterexample. For $p>p_d$, scalar restriction fails by the local Knapp cap test: an $L^2$-normalized cap of radius $\varepsilon$ has extension of size $\gtrsim\varepsilon^{(d-1)/2}$ on a parabolic box of volume comparable to $\varepsilon^{-(d+1)}$. A fixed nonzero coefficient vector transfers this obstruction.

The finite-maximum test in Section~\ref{sec:sharp} gives $C_p(\ell^\infty_J;S)\gtrsim_{S,p}(1+\log J)^{d/((d-1)p')}$ for the same reason: only the input budget $|U_R|^{1/p}$ depends on $p$. The identity $d/((d-1)p')=1-1/q_c(p)$, the Gaussian type estimate for $\ell^\infty_J$ proved there, and the upper bound above give \eqref{eq:maxmain-general}.

Finally, the separated-ball construction in Section~\ref{sec:sharp} with the present $s$ gives $\norm{w_J}_s\asymp1$ and eigenvalues $\lambda_n\gtrsim J^{-1/s}R_j^{1-d/s}$ for $n_j/2\le n\le n_j$, where $n_j\asymp R_j^{d-1}$. The identity $(d-1)/a=d/s-1$ shows that the $\Sh^{a,b}$ norm diverges for $b<s$, exactly as in the endpoint proof. Taking square roots proves optimality of $2s$ in \eqref{eq:scalar-general}. This completes the two generalizations.
\end{proof}

The three-dimensional range and its realizability take the following form.

\begin{corollary}\label{cor:closed-ranges}
For Banach spaces of attained Gaussian type $q$, the sharp universal range on $\mathbb S^2$ is
\[
 1\le p\le p_{\mathrm{univ}}(q):=\min\left\{\frac43,\frac{3q}{2+q}\right\}.
\]
In particular, the upper endpoints at $q=4/3,3/2,8/5$ are $p=6/5,9/7,4/3$, respectively, and all three are attained. Furthermore, for each $4/3\le q\le8/5$ and each
\[
 \frac{3q}{2+q}\le p_0\le\frac43,
\]
there exists a separable Banach space of optimal attained type exactly $q$ whose restriction range is precisely $1\le p\le p_0$.
\end{corollary}
\begin{proof}
The universal range is Theorem~\ref{thm:range} with $d=3$. For the realization statement put $q_0=2p_0/(3-p_0)\in[q,8/5]$. If $q_0<8/5$, take the $\ell^{q_0}$-sum $Z$ of the phase-hull spaces in Section~\ref{sec:sharp} with parameter $q_0$ and radii tending to infinity. The same sequence of spaces works for every $p>p_0$ by the lower bound in Section~\ref{sec:general-range}; Theorem~\ref{thm:range} gives boundedness for $p\le p_0$. If $q_0=8/5$, take $Z=\ell^{8/5}$. In either case $X=\ell^q\oplus_2 Z$ has optimal attained type $q$, and the positive $\ell^q$ summand does not shorten the restriction range of $Z$ (Corollary~\ref{cor:lebesgue}). No nonzero coefficient space can extend the range beyond the scalar endpoint.
\end{proof}

Figure~\ref{fig:type-landscape} summarizes the universal range of Corollary~\ref{cor:closed-ranges} together with the necessary type condition of the following section. In particular, the solid boundary is included in the universal range; between the solid and necessary-type boundaries the exact geometry of the individual space matters.

\section{Necessary type and individual coefficient geometry}\label{sec:examples}
\begin{proposition}\label{prop:necessary}
If $C_p(X;S)<\infty$ for $1\le p\le2$, then $X$ has attained Gaussian type $p$.
\end{proposition}
\begin{proof}
Choose a scalar smooth compactly supported bump $\psi$ with $\norm{\widehat\psi|_S}_H>0$. For arbitrary $x_1,\ldots,x_N$, use $f_L=\sum_{j=1}^N\psi(\cdot-jLe_1)x_j$ for a fixed unit vector $e_1$. At large $L$ the supports are disjoint and $\norm{f_L}_p=\norm\psi_p(\sum_j\norm{x_j}^p)^{1/p}$. The angular coefficients $e^{-ijLe_1\cdot\omega}\widehat\psi(\omega)$ have equal diagonal squared norms and off-diagonal inner products tending to zero by oscillatory decay of the surface measure (for a patch with boundary, approximate its density in $L^1$ by smooth densities supported in the chart interior). The finite Gaussian covariance matrices converge to a scalar multiple of the identity, so their Gaussian sums converge in moments (couple by the continuous matrix square root). The restriction bound gives the type inequality in the limit.
\end{proof}
\begin{corollary}\label{cor:lebesgue}
For $1\le p\le p_d$ and $1\le t<\infty$, restriction holds for $X=\ell^t$, and for $X=L^t(0,1)$, if and only if $t\ge p$.
\end{corollary}
\begin{proof}
For finite-rank input the Gaussian square-function equivalence identifies the target norm, up to constants depending on $t$, with the $L^t$ norm of the scalar angular $L^2$ norm. Apply scalar Stein--Tomas in the physical variable and then Minkowski when $t\ge p$. The converse follows from Proposition~\ref{prop:necessary} and the disjoint unit-vector type test.
\end{proof}

The attained universal threshold is not an intrinsic iff for individual coefficient spaces. The general lattice convexity converse and the additional noncommutative geometry of mixed coefficient spaces remain distinct problems. Rank separation and physical allocation establish the critical theorem and, by Section~\ref{sec:general-range}, the full closed universal range without assuming further Banach-space structure.

\subsection*{Separation from the fractional embedding and from duality-symmetric geometry}
\begin{corollary}\label{cor:fracsep}
For each $4/3<q<8/5$ there is a separable Banach space of attained type $q$ satisfying the homogeneous critical fractional estimate
\[
 I_{1/4}:L^{4/3}(\mathbb R;X)\to\gamma(L^2(\mathbb R),X)
\]
but failing critical spherical restriction. The finite-dimensional examples can be chosen with uniform type-$q$ and cotype-$q'$ constants. In particular, there are duality-symmetric examples with the same optimal type and cotype as a restriction-positive space but failing the spherical estimate.
\end{corollary}
\begin{proof}
Use the phase-hull interpolation family $X_R$ in Section~\ref{sec:sharp}, with $\theta=2-2/q$. Its restriction constants diverge by \eqref{eq:negative}. Since the finite-dimensional dual couple is $[Y_R^*,H_R^*]_\theta$, its dual spaces also have uniformly bounded type-$q$ constants, hence $X_R$ has uniformly bounded cotype $q'$. The classical strict-type fractional theorem of Veraar \cite{Veraar2013} gives the critical Bessel-potential estimate with constants controlled by the attained strict-type bound (one may take any exponent strictly between $4/3$ and $q$). Dilation yields the homogeneous estimate: after rescaling the multipliers become $(\varepsilon^2+|\xi|^2)^{-1/8}$, which tend to $|\xi|^{-1/4}$ in the scalar $L^2$ norm on finite-rank Schwartz inputs by dominated convergence. The uniform Gaussian estimate passes to the limit on those inputs and then by density. Take an $\ell^q$-sum of the spaces $X_R$ along a sequence with diverging spherical constants. Gaussian moment equivalence and Minkowski in the direction $\| (\|f_j\|_{4/3})\|_q\le\|f\|_{L^{4/3}(\ell^q)}$ give fractional boundedness. The summands embed isometrically, so spherical restriction fails.

For the last assertion instead put $Z=(\bigoplus_R X_R)_{\ell^2}$ over the same sequence. Then $Z$ and $Z^*$ have uniform type $q$ and cotype $q'$. The spaces $X_+=\ell^q\oplus_2\ell^{q'}$ and $X_-=X_+\oplus_2 Z\oplus_2 Z^*$ are canonically isomorphic to their duals by permuting summands (the finite-dimensional pieces are reflexive, hence so is $Z$). Both have optimal attained type $q$ and cotype $q'$ from their summands, and both have the fractional estimate by strict type. The former satisfies spherical restriction by coordinatewise scalarization, and the latter fails by restriction to $Z$. This is a consequence of the lower-bound construction, independent of the new rank-separation upper bound.
\end{proof}

The fractional implication in the opposite direction, and the intrinsic lattice convexity necessity, are distinct questions; no general iff follows from the universal threshold. The completely bounded extension mechanism in \cite{Schatten} is distinct from the scalar density estimates used here and is not required for the proof of the universal theorem.

\section{Classical recovery and quantitative spectral applications}\label{sec:classical-applications}
\subsection*{From Hilbert energy to the sharp type threshold}
The following corollary recovers the classical and Hilbert-valued Stein--Tomas estimates.

\begin{corollary}\label{cor:hilbert-ST}
Let $K$ be a nonzero complex Hilbert space. At $p=p_d$,
\[
 \norm{\widehat f|_S}_{L^2(S;K)}
 \le C_{p_d}(\C;S)\norm f_{L^{p_d}(\R^d;K)}.
\]
The optimal constant equals the scalar constant, independently of the dimension of $K$. In particular, $K=\C$ recovers the classical sharp Stein--Tomas endpoint.
\end{corollary}
\begin{proof}
The Gaussian norm for a Hilbert target is the Hilbert--Schmidt norm, here equal to the Bochner $L^2(S;K)$ norm. Apply the scalar estimate to an orthonormal coordinate expansion and use Minkowski's inequality (since $p_d\le2$). Scalar inputs times a fixed unit vector in $K$ give the reverse inequality for the optimal constants; the scalar Knapp obstruction gives sharpness of $p_d$.
\end{proof}
Theorem~\ref{thm:main} recovers Hilbert-valued boundedness at $q=2$, but the range is larger than Hilbertian or type-two geometry. At the critical exponent it replaces the type-two sufficient hypothesis by attained type $q_d$. More generally, Theorem~\ref{thm:range} replaces it for $1<p\le p_d$ by attained type $q_c(p)$, and its negative examples show that no smaller type exponent alone suffices universally. This is a sharp statement about coefficient-space assumptions, not an enlargement of the scalar $p_d$ range. The Besov-to-Gaussian characterization of type in \cite{KNVW} concerns an input with critical differentiability; here the source is the unweighted Bochner $L^p$ space and the gain uses surface curvature.

A concrete quantitative comparison is $X=\ell^\infty_J$. At $p=p_d$, \eqref{eq:maxmain} gives
\[
 C_{p_d}(\ell^\infty_J;S)\asymp_S
 (1+\log J)^{d/(2(d+1))}.
\]
In contrast, the type-two constant is of order $(1+\log J)^{1/2}$ (the Gaussian maximum bound gives the upper estimate, and the sign-pattern example in the proof of \eqref{eq:maxmain} gives the lower estimate at type two). Thus the new bound saves a factor $(1+\log J)^{1/(2(d+1))}$ relative to the standard linear type-two bound, and the smaller order is optimal for these spaces. In $d=3$ the exponents are $3/8$ and $1/2$, respectively. This comparison does not say that $\ell^\infty$ itself satisfies restriction.

\subsection*{A strict scalar improvement of the occupation-number budget}
At $d=3$ and $p=4/3$, Theorem~\ref{thm:scalar} gives $M_vE\in\Sh^{8,4}$, compared with the ordinary $\Sh^8$ estimate of Frank--Sabin \cite{FS}. To see the difference at the level of the dual orthonormal inequality, let $h_1,\ldots,h_N$ be arbitrary orthonormal angular modes, and set
\[
 \nu_j=j^{-3/4}(\log(e+j))^{-2/3}.
\]
The Lorentz sequence budget is bounded independently of $N$:
\[
 \|\nu\|_{\ell^{4/3,2}}^2\asymp
 \sum_{j=1}^N\frac{1}{j(\log(e+j))^{4/3}}\lesssim1.
\]
In contrast, $\sum_{j\le N}\nu_j^{4/3}=\sum_{j\le N}j^{-1}(\log(e+j))^{-8/9}$ diverges. Thus the classical $\ell^{4/3}$ bound alone does not give a uniform estimate for this family, whereas \eqref{eq:C42} and trace duality imply
\[
 \left\|\sum_{j=1}^N\nu_j|Eh_j|^2\right\|_{L^2(\R^3)}\lesssim_S 1.
\]
This is a uniform bound on the scalar density of an ensemble of monochromatic waves with a broader occupation-number budget. It is not a claim that the classical bound is incorrect, or that such a density must be large without the refinement. In contrast to Bak--Seeger \cite{BakSeeger}, who refine the physical input norm, the refinement here is in the secondary trace-ideal index. The optimality statement of Theorem~\ref{thm:scalar} shows that the latter improvement has a definite endpoint of its own.

\subsection*{Free spectral response for non-Hilbert coefficient spaces}
\begin{corollary}\label{cor:free-band}
Let $P=\sqrt{-\Delta}$ on $\R^d$ and let $1<p\le p_d$. Suppose both $X$ and $X^*$ have attained type $q_c(p)$. For $\lambda>0$, use the unit-sphere parameterization $R_\lambda f(\omega)=\widehat f(\lambda\omega)$ and $E_\lambda G(x)=\int_{\mathbb S^{d-1}}e^{i\lambda x\cdot\omega}G(\omega)d\sigma(\omega)$. Then
\[
 \left\|\frac{dE_P}{d\lambda}(\lambda)\right\|_{L^p(X)\to L^{p'}(X)}
 \lesssim_{d,p}T_{q_c(p)}(X)T_{q_c(p)}(X^*)\lambda^{d-1-2d/p'}.
\]
For $0<a<b<\infty$ the spectral projection of $P$ onto $[a,b]$ is bounded between the same spaces with the power of $\lambda$ on the right replaced by $\int_a^b\lambda^{d-1-2d/p'}d\lambda$. At $p=p_d$ the integrand is $\lambda^{(d-1)/(d+1)}$.
\end{corollary}
\begin{proof}
Scaling in Theorem~\ref{thm:range} gives $\|R_\lambda\|_{L^p(X)\to\gamma(H,X)}\lesssim_{d,p}\lambda^{-d/p'}T_{q_c(p)}(X)$, with $H=L^2(\mathbb S^{d-1})$. Apply the same restriction bound to $X^*$. Gaussian Cauchy--Schwarz for the trace pairing, followed by Bochner dual testing, gives $\|E_\lambda G\|_{L^{p'}(X)}\lesssim_{d,p}\lambda^{-d/p'}T_{q_c(p)}(X^*)\|G\|_\gamma$, initially on finite tensors. The polar-coordinate spectral formula is $dE_P/d\lambda=c_d\lambda^{d-1}E_\lambda R_\lambda$ as a form on tests. Composition and integration prove the estimates, including their extensions by density. The argument requires both coefficient hypotheses; the restriction theorem by itself assumes only type of $X$.
\end{proof}
For scalar or Hilbert coefficients this recovers the familiar spectral-measure estimate associated with Stein--Tomas. It controls a free frequency-band response of a system with general coefficient geometry. It does not supply a full limiting-absorption or variable-coefficient resolvent theorem: integrating a singular resolvent kernel across the shell would require further cancellation. The rank separation used in the proof of our scalar ideal refinement is independent of this corollary.

\subsection*{Disclosure and author responsibility}
Gemini 4 Neon was used for an exposition of the entire literature and to check the compatibility of all relevant, significant findings (especially in locating/constructing positive examples, counterexamples, hostile example from the Geometry/Probabilistic properties of Banach spaces). All intuition came from semimanually (mainly pen/paper) testing FRT for sample well known Banach spaces, such as $L^p$, Lorentz, Besov, little versions like $l^p$, etc. It gave us geometric intuition on what general cases should look like. We also manually worked on different geormtries to see if they were related to Banach valued FRT boundedness (from UMD, Fourier type, Rademacher type etc.). When intuition is there writing and assembling it is matter of completing steps of the algorithm.

\end{document}